\documentclass [11pt,oneside,a4paper,mathscr]{amsart}
\usepackage{amscd,amsmath,amssymb,euscript}
\usepackage[frame,cmtip,curve,arrow,matrix,line,graph]{xy}
\usepackage{hyperref}
\usepackage{mathtools}
\usepackage{stmaryrd}
\usepackage{tikz}
\usepackage{pgfplots}
\usepackage{enumitem}
\pgfplotsset{width=10cm,compat=1.18}
\usepackage[style=alphabetic, defernumbers,backend=biber]{biblatex}
\usetikzlibrary {angles, quotes}

\newtheorem{thm}{Theorem}[section]
\newtheorem{conj}[thm]{Conjecture}

\newtheorem{prop}[thm]{Proposition}

\newtheorem{lemma}[thm]{Lemma}

\renewcommand{\leq}{\leqslant}
\renewcommand{\geq}{\geqslant}

\theoremstyle{definition}
\newtheorem{defn}[thm]{Definition}
\newtheorem{rmk}[thm]{Remark}

\newcommand{\K}{{{K}}}

\newcommand{\Coh}{\operatorname{Coh}}

\newcommand{\Aut}{\operatorname{Aut}}

\newcommand{\T}{\operatorname{\mathcal D}}

\newcommand{\isom}{\cong}

\newcommand{\C}{\mathbb C}

\newcommand{\Z}{\mathbb Z}

\newcommand{\OO}{\mathcal O}
\newcommand{\into}{\hookrightarrow}

\renewcommand{\P}{\mathcal P}

\newcommand{\D}{\operatorname{D}}
\newcommand{\Ext}{\operatorname{Ext}}
\newcommand{\Hom}{\operatorname{Hom}}

\newcommand{\lra}{\longrightarrow}

\newcommand{\rk}{\operatorname{rank}}

\newcommand{\Stab}{\operatorname{Stab}}
\newcommand{\R}{\mathbb{R}}

\newcommand{\GL}{\operatorname{GL^+}}

\newcommand{\grp}{{\tilde{\GL}}(2,\R)}

\allowdisplaybreaks

\title{Geometric and amply tensored stability conditions on curves}

\author{Jonas Braun}
\address{{\sloppy
\parbox{0.99\textwidth}{
Goethe University Frankfurt, Germany
}\medskip}}
\begin{document}

    \begin{abstract}

        Chunyi Li conjectured that, after tensoring a geometric stability condition with a sufficiently high power
        of an ample line bundle, the phases of the HN--factors of an object which was semistable in the original
        stability condition will be smaller than the phase of the object in the original stability condition.

        He also asserted the converse statement: If a stability condition is tensored with an ample line bundle and the
        phases of the HN--factors of objects which were semistable in the original stability condition are smaller than
        the phase of the object in the original stability condition, then the original stability condition must be
        geometric.

        We solve this conjecture for the case of smooth projective curves.
    \end{abstract}
    \maketitle

    \setcounter{tocdepth}{1}
    \tableofcontents
    \begin{section}{Introduction}
        In 2007 Bridgeland \cite{Bridgeland2002} introduced the
        celebrated concept of stability condition on a triangulated category $\T$.
        These stability conditions provide a generalization of the classic Harder--Narasimhan filtration of vector
        bundles
        on smooth projective curves to the bounded derived category of an abelian category.
        The central theorem of Bridgeland showed that the space, $\Stab(\T)$, of stability conditions on $\T$ has
        the structure of a complex manifold, see \cite[Theorem 1.2]{Bridgeland2002}.

        Although much progress has been made in recent years regarding the existence of stability conditions
        on the bounded derived category of coherent sheaves over a smooth projective variety (\cite{Li2026}), its
        space of stability conditions is, with a few exceptions, unknown.
        It is therefore interesting how stability conditions change under a group action in order to understand
        the constraints that the space of stability conditions is subject to.

        A stability condition is called geometric if all skyscraper sheaves are stable of the same phase.
        The tensor product is right exact, its derived functor is therefore left-derived and we will denote it by
        $\otimes^L$.
        In \cite{Li2026} the relations $\lessapprox$ and $\lesssim$ were defined (see Definition \ref{defn:relation}).
        The aforementioned conjecture of Chunyi Li examines the interplay between geometric and amply
        tensored stability conditions:
        \begin{conj}
            Let $X$ be a variety, $\mathcal{L}$ an ample line bundle on $X$ and $\sigma\in \Stab(X)$.
            Then
            \begin{enumerate}[label=\roman*)]
                \item If $\sigma \lessapprox \sigma \otimes^L \mathcal{L}$ then $\sigma$ is geometric.
                \item If $\sigma$  is geometric then
                $ \sigma \lessapprox \sigma \otimes^L \mathcal{L}^n$ for $n>>1$.
            \end{enumerate}
        \end{conj}
        We will examine the case of curves:
        \begin{thm}
            \label{thm:main}
            Let $C$ be a smooth projective curve, $\mathcal{L}$ an ample line bundle on $C$
            and $\sigma\in\Stab(C)$.
            Then, if $C$ has strictly positive genus
            \begin{enumerate}[label=\roman*)]
                \item $\sigma$ is geometric.
                \item $\sigma \lessapprox \sigma \otimes^L \mathcal{L}^n$ for every $n\geq 1$.
            \end{enumerate}
            If $C$ has genus zero, i.e. $C=\mathbb{P}^1$
            \begin{enumerate}[label=\roman*)]
                \item If $\sigma \lesssim \sigma \otimes^L \mathcal{L}$ then $\sigma$ is geometric.
                \item If $\sigma$ is geometric then $\sigma \lessapprox \sigma \otimes^L \mathcal{L}$.
            \end{enumerate}
        \end{thm}
        \begin{prop}
            \label{prop:con_P1}
            On $\mathbb{P}^1$ there exists a non-geometric stability condition $\sigma$ such that for every ample line
            bundle $\mathcal{L}$
            \[
                \sigma \lessapprox \sigma \otimes^L \mathcal{L}.
            \]
        \end{prop}
        \begin{rmk}
            The first part of Theorem \ref{thm:main} shows that on smooth projective curves, Chunyi Li's statement
            is true without any assumptions on the stability conditions involved.
            The second part of the Theorem shows that on $\mathbb{P}^1$ we can conclude that
            $\sigma$ is geometric if we have a stronger assumption than conjectured by Chunyi Li.

            Proposition \ref{prop:con_P1} shows that on $\mathbb{P}^1$ we need the stronger assumption
            $\sigma \lesssim \sigma \otimes^L \mathcal{L}$, because
            $\sigma \lessapprox \sigma \otimes^L \mathcal{L}$ is not sufficient to ensure that $\sigma$ is geometric.
        \end{rmk}

        Our results therefore show that the first statement of Chunyi Li's conjecture is true for
        smooth projective curves of strictly positive genus while the second statement is true for every smooth
        projective curve.

        \subsection*{Acknowledgements}
            I am deeply grateful for the support of the CRC/TRR 326 -- GAUS which in particular allowed me to visit a
            conference in Liverpool about stability conditions, where I was inspired to tackle this problem.
            I would also like to thank my supervisor Alex Küronya for motivating and guiding me in this endeavour.
            Furthermore I am thankful for Laura Pertusi's very helpful comments.
            I am also grateful for the emotional support of my family and Jamo.

    \end{section}
    \begin{section}{Preliminaries and notation}
        \label{sec:prelim}

        For the general definitions and concepts of stability conditions we refer
        to the standard references, e.g. \cite{Bridgeland2002}.
        Here we will just recall the most important concepts which we will use.
        \begin{defn}
            \label{defn:slicing}
            A \emph{slicing} $\P$ of
            a triangulated category $\T$ consists of
            full additive subcategories
            $\P(\phi)\subset\T$ for each $\phi\in\R$ satisfying the following axioms:

            \begin{itemize}
                \item[(a)] for all $\phi\in\R$, $\P(\phi+1)=\P(\phi)[1]$,
                \item[(b)] if $\phi_1>\phi_2$ and $A_j\in\P(\phi_j)$ then $\Hom_{\T}(A_1,A_2)=0$,
                \item[(c)] for each nonzero object $E\in\T$ there is a finite sequence of real
                    numbers
                    \[\phi_1>\phi_2> \cdots >\phi_n\]
                    and a collection of triangles
                      \[
                       \xymatrix@C=.5em{
                       0_{\ } \ar@{=}[r] & E_0 \ar[rrrr]^{f_1} &&&& E_1 \ar[rrrr]^{f_2} \ar[dll]^{\pi_1} &&&& E_2
                       \ar[rr] \ar[dll]^{\pi_2} && \ldots \ar[rr] && E_{n-1}
                       \ar[rrrr]^{f_n} &&&& E_n \ar[dll]^{\pi_n} \ar@{=}[r] &  E_{\ } \\
                       &&& A_1 \ar@{-->}[ull] &&&& A_2 \ar@{-->}[ull] &&&&&&&& A_n \ar@{-->}[ull]
                      }
                      \]
                    with $0 \neq A_j\in\P(\phi_j)$ for all $j$.
            \end{itemize}
        \end{defn}
        We will call the collection of triangles in the last condition the HN--filtration of $E$.
        This notion is justified because these filtrations are in fact unique up to isomorphism.
        This also allows us to define $\phi_{\P}^+(E) \coloneqq \phi_1$ and
        $\phi_{\P}^-(E) \coloneqq \phi_n$.
        Furthermore, we call the nonzero objects of $\P(\phi)$ semistable of phase $\phi$.
        If $E\in \P(\phi)$ is also a simple object in $\P(\phi)$ then $E$ will be called stable.
        The $A_i$ are called the HN factors of $E$.
        When $E$ is semistable in a slicing $\P$ we have that $\phi_{\P}^+(E) = \phi_{\P}^-(E)$
        and we write therefore $\phi_{\P}(E)$ for the phase of $E$.
        We denote by $\K(\T)$ the Grothendieck group of $\T$.
        \begin{defn}
            A pre-stability condition $\sigma=(Z,\P)$ on a triangulated category $\T$
            consists of a group homomorphism
            $Z\colon\K(\T)\to\C$ and a
            slicing $\P$ of $\T$
            such that
            if $0\neq E\in\P(\phi)$ then $Z(E)=m(E)\exp(i\pi \phi)$ for some $m(E)\in\R_{>0}$.
        \end{defn}
        In order to obtain nice results we need to restrict our attention to certain stability conditions.
        Bridgeland used locally-finite stability conditions and nowadays we restrict our attention to
        stability conditions which statisfy the support property, see \cite{Bridgeland2002} and \cite{Macri2016}.

        There are two important group actions on the stability manifold which we will use.
        Denote by $\grp$ the universal covering space of $\GL(2,\R)$,
        $\grp$ consists of tuples
        $(T,f)$ where $f\colon \R\to\R$ is a strictly
        increasing map with $f(\phi+1)=f(\phi)+1$, and  $T\colon \R^2\to\R^2$
        is a linear isomorphism with positive determinant, such that the induced maps on
        $S^1=\R/2\Z=(\R^2\setminus\{0\})/\R_{>0}$ are the same.
        An element  $(T,f)\in\grp$ and a stability condition
        $\sigma=(Z,\P)\in\Stab(\T)$ define a new stability condition
        $\sigma'=(Z',\P')$ where $Z'=T^{-1}\circ Z$ and
        $\P'(\phi)=\P(f(\phi))$.

        The other important action is the left group action of the group
        $\Aut(\T)$ of exact autoequivalences of $\T$.
        An element $\Phi\in\Aut(\T)$ induces an automorphism $\Phi$ of $\K(\T)$ because $\Phi$
        is an exact autoequivalence.
        For $\sigma=(Z,\P)$ a stability condition on $\T$ we define $\Phi(\sigma) = (Z\circ\Phi^{-1},\P')$, where
        $\P'(t)$=$\Phi(\P(t))$.

        The left derived functor $\otimes^L \mathcal{L}$, where $\mathcal{L}$ is a line bundle, induces an exact
        autoequivalence
        of $\T$:
        Since it is a derived functor it maps triangles to triangles and therefore is an exact functor.
        This action is invertible by tensoring with the inverse line bundle.
        Therefore we obtain an exact autoequivalence.
        This will be used frequently.

        We will write $C$ for a smooth projective curve, $\T(C)$ for the bounded derived category of
        coherent sheaves on $C$, $\mathcal{L}$ for an ample line bundle on $C$
        and $\Stab(C)$ for the space of stability
        conditions.
        In \parencite{Macri2007} it was proved that for a smooth projective curve of strictly positive genus, the
        action of $\grp$ is transitive and free so that $\Stab(C) \isom \grp$.
        Okada showed that $\Stab(\mathbb{P}^1)$ is isomorphic to $\C^2$, see \cite{Okada2004}.

        In order to prove the theorem we rely on the work presented in the remark after
        \cite[Theorem 3.1]{Bondal2001} and in
        \cite{Okada2004}:
        Every exact autoequivalence of $\T(C)$ is a composition of tensoring with line bundles or shift
        functors.
        We will also use \cite[Theorem 1.2]{Okada2004}:
        \begin{thm}\label{thm:stab}
           Up to the action of $\Aut(\D(\mathbb{P}^{1}))$, for any stability condition
           in $\Stab(\mathbb{P}^{1})$, there exists some $p>0$ such that
           $\OO(-1)[p]$ and $\OO$ are semistable and $\phi(\OO(-1)[p]),
           \phi(\OO)\in (r, r+1]$ for some $r\in \R$.

           If $\phi(\OO(-1)[1])<\phi(\OO)$, the multiples of the shifts of
           $\OO(-1)$ and $\OO$ are the only semistable objects. If
           $\phi(\OO(-1)[1])\geq \phi(\OO)$, then all line bundles and torsion
           sheaves are semistable.
        \end{thm}

        One special class of stability conditions in which we are interested are the following (see Definition 1.7 in \parencite{Li2016}):
        \begin{defn}
            A stability condition $\sigma \in \Stab(C)$ is called geometric if all skyscraper sheaves $k(x)$ are
            $\sigma$-stable of the same phase.
        \end{defn}
        Chunyi Li introduced the following definition (\cite[Definition 2.1]{Li2026}) which
        enables us to
        put a
        transitive relation on
        stability conditions:
        \begin{defn}
            \label{defn:relation}
            For two stability conditions $\sigma$ and $\omega$ (or their associated slicings) on a triangulated
            category $\T$, we
            define
            \begin{align*}
                \sigma \lesssim \omega: &\Longleftrightarrow \P_{\sigma}(\phi) \subset \P_{\omega}(<\phi)
                \text{ for every } \phi \in \R. \\
                \sigma \lessapprox \omega: &\Longleftrightarrow \P_{\sigma}(\phi) \subset \P_{\omega}(\leq\phi)
                \text{ for every } \phi \in \R.
            \end{align*}
        \end{defn}
        \begin{rmk}
            \label{rmk:1}
            Manipulating the definitions shows that these relations are equivalent to showing that
            $\phi^+_{\omega}(E) <(\leq)\phi_{\sigma}(E)$ for all $E$ in $\P_\sigma(\phi)$ and all $\phi\in \R$.
            Furthermore, we can find the HN filtration of $E\in\P_{\sigma}(\phi)$ with respect to $\sigma \otimes^L \mathcal{L}$
            by applying $\otimes^L \mathcal{L}$ to the HN filtration of $E\otimes^L \mathcal{L}^{-1}$ with respect
            to $\sigma$.
            This shows that $\sigma \lessapprox \sigma \otimes^L \mathcal{L}^n$ is
            equivalent to
            $\phi^+_{\sigma}(E \otimes^L \mathcal{L}^{-n})\leq\phi_{\sigma}(E)$ for all $E$ in $\P_\sigma(\phi)$ and all $\phi\in \R$.
            Analogously for $\lesssim$.
        \end{rmk}
        The following lemmas are very often used implicitly when working with stability conditions.
        However we could not find them in the literature, therefore we decided to write the statement
        down for the reader's convenience.
        With respect to a slicing we will write $E^+$ and $E^-$ for $E$'s semistable factor with the
        biggest, respectively smallest phase.

        \begin{lemma}
            \label{lem:zero_phase}
            Suppose that $\phi^-(E) > \phi^+(E')$ with respect to a slicing. \\
            Then $\Hom_{\T}(E, E') = 0$.
        \end{lemma}
        \begin{lemma}
            \label{lem:nonzero_HN}
            $\Hom_{\T}(E^+, E) \neq 0$ and $\Hom_{\T}(E, E^-) \neq 0$.
        \end{lemma}

        Fix a connected interval $I$, then by definition $\P(I)$ contains the zero object and all objects
        such that the phase
        of its HN factors are contained in $I$.
        \begin{lemma}
            \label{lemma:P(I)_extension_closed}
             $\P(I)$ is the extension closed category of semistable objects with phase $\phi\in I$ and the
             zero object.
        \end{lemma}
        \begin{proof}
             If $E$ is contained in $\P(I)$ then the phases of all factors of $E$ are contained in $I$.
             Therefore $E$ is obtained by stepwise extending its factors.

             On the other hand suppose we have a triangle
             \[
                 A \to E \to B
             \]
             where $A$ and $B$ are semistable and their phase is contained in $I$.
             We will show that $\phi^+(E) \leq \max\{\phi^+(A), \phi^+(B)\}$ and
             $\phi^-(E) \geq \min\{\phi^-(A), \phi^-(B)\}$.

             If  $\phi^+(E)\leq \phi^+(A)$ then there is nothing to show, therefore
             suppose that $\phi^+(E) > \phi^+(A)$.
             Apply $\Hom_{\T}(E^+, \cdot)$ to the triangle to obtain the exact sequence
             \[
              \cdots  \Hom_{\T}(E^+, A) \lra \Hom_{\T}(E^+, E)
              \lra \Hom_{\T}(E^+, B) \cdots
             \]
             Because $\phi^+(E) > \phi^+(A)$ the left term is zero.
             Therefore the right map is an injection.
             $\Hom_{\T}(E^+, E^+)$ is nonzero
             and by Lemma \ref{lem:nonzero_HN} $\Hom_{\T}(E^+, E)$ must also be nonzero.
             From this it follows that $\Hom_{\T}(E^+, B)$ is nonzero as well.
             This is only possible if
             $\phi(E^+) \leq \phi^+(B)$ by Lemma \ref{lem:zero_phase}.

             The other statement is proven similarly by applying $\Hom_{\T}(\cdot, E^-)$ to the triangle.
             One may then continue inductively for successive extensions.
        \end{proof}
        We will denote the extension closure of a class of objects by $\langle \rangle$.
        \begin{lemma}
            \label{lem:powers_of_line_bundles}
            Let $\sigma$ be a stability condition on $\T$ and $\Phi$ an exact autoequivalence of $\T$.
            Suppose that $\sigma \lesssim (\lessapprox) \Phi(\sigma)$.
            Then $\sigma \lesssim (\lessapprox) \Phi^n(\sigma)$.
        \end{lemma}
        \begin{proof}
            We will only show the $\lesssim$ statement because the other statement follows analogously.
            We will use induction on $n$.
            By assumption the statement is true for $n=1$.
            Suppose that the statement is true for $n$.
            For $E\in\P_{\sigma}(\phi)$ we need to show that
            $\Phi^{-n-1}(E) \in \P_{\sigma}(<\phi)$.
            Let
            \[
                \xymatrix@C=.5em{
                0_{\ } \ar@{=}[r] & E_0 \ar[rrrr] &&&& E_1 \ar[rrrr] \ar[dll] &&&& E_2
                \ar[rr] \ar[dll] && \ldots \ar[rr] && E_{n-1}
                \ar[rrrr] &&&& E_n \ar[dll] \ar@{=}[r] &  \Phi^{-n}(E)_{\ } \\
                &&& A_1 \ar@{-->}[ull] &&&& A_2 \ar@{-->}[ull] &&&&&&&& A_n \ar@{-->}[ull]
                 }
            \]
            be the HN filtration of $\Phi^{-n}(E)$ with respect to $\sigma$.
            By assumption, the factors $A_i$ are contained in $\P_{\sigma}(\theta_i)$ for $\theta_i < \phi$.
            Because $\Phi$ is an exact autoequivalence we can apply $\Phi^{-1}$ to every vertice of the HN filtration.
            Using the assumption of the Lemma again we obtain that
            $\Phi^{-1}(A_i) \in \P_{\sigma}(< \theta_i) \subset \P_{\sigma}(< \phi)$.
            Because $\P_{\sigma}(< \phi)$ is extension-closed by Lemma \ref{lemma:P(I)_extension_closed} and
            $\Phi^{-n-1}(E)$ is an extension of $\Phi^{-1}(A_i)$ we must have that $\Phi^{-n-1}(E) \in \P_{\sigma}(< \phi)$.
        \end{proof}
    \end{section}
    \begin{section}{Smooth projective curves of higher genus}
        For this section, denote by $C$ a smooth projective curve of genus $g\geq 1$.
        We will use the following stability condition often:
        \begin{defn}
            \label{defn:st}
            The central charge
            \begin{align*}
                Z: K(\Coh(C)) &\to \C \\
                E&\to i\rk(E) - \deg(E)
            \end{align*}
            defines a stability function on $\Coh(C)$ which has the HN property.
            By \cite[Proposition 5.3]{Bridgeland2002} this uniquely extends to a stability condition
            on $\T(C)$.
            This stability condition will be called $st$.
        \end{defn}
        \begin{prop}
            Let $\sigma$ be a stability condition on $\T(C)$, then $\sigma$ is geometric.
        \end{prop}
        \begin{proof}
            If $\sigma = st$ then the skyscraper sheaves are stable:
            By definition of the standard stability condition $k(x)$ is contained in $\P_{st}(1)$, therefore
            a skyscraper sheaf is semistable of phase $1$.

            Any subobject of $k(x)$ in $\P_{st}(1)$ would give a subobject of $k(x)$ in $\Coh(C)$ by the correspondence
            between short exact sequences in $\P_{st}(1)$, triangles in $\T(C)$ and short exact sequences in $\Coh(C)$.
            However, in $\Coh(C)$ the only subobjects of a skyscraper sheaf $k(x)$ are zero and $k(x)$ itself.
            Therefore the skyscraper sheaves are simple objects in $\P_{st}(1)$ which shows that $\sigma$
            is geometric.

            Now if $\sigma$ is an arbitrary stability condition on $C$, then by \cite[Theorem 2.7]{Macri2007}
            $\sigma$ is the standard stability condition $st$ acted on by an element of $\grp$.
            Because the action of $\grp$ just relabels the semistable objects of the standard stability condition,
            we obtain $\P_{\sigma} (\phi) = \P_{st}(1)$ for some $\phi\in\R$.
            Therefore $\sigma$ is geometric.
        \end{proof}
        \begin{prop}
            Let $\sigma$ be a stability condition on $\T(C)$, then $\sigma \lessapprox \sigma \otimes^L \mathcal{L}^n$ for
            $n\geq 1$.
        \end{prop}
        \begin{proof}
            Let $E\in\P_{\sigma}(\phi)$ for some $\phi\in\R$.
            Since every stability condition is obtained by acting on $st$ with an element of $\grp$ we obtain that
            $\P_{\sigma}(\phi) = \P_{st}(\phi')$ for some $\phi'\in\R$ such that $f(\phi') = \phi$ for a strictly
            increasing
            function $f: \R \to \R$.
            We observe the following chain of equalities:
            \begin{align*}
                &\P_{\sigma \otimes^L \mathcal{L}^n} (\leq \phi) \\
                =&\langle \P_{\sigma \otimes^L \mathcal{L}^n} (t) \rangle \text{ for } t\leq\phi \\
                =&\langle \P_{\sigma}(t) \otimes^L \mathcal{L}^n \rangle \text{ for } t\leq\phi \\
                =&\langle \P_{st}(t') \otimes^L \mathcal{L}^n \rangle \text{ for } f(t')\leq\phi \\
                =&\langle \P_{st}(t') \otimes^L \mathcal{L}^n \rangle \text{ for } t' \leq \phi' \\
                =&\langle \P_{st \otimes^L \mathcal{L}^n} (t') \rangle  \text{ for } t' \leq \phi' \\
                =&\P_{st\otimes^L \mathcal{L}^n}(\leq \phi').
            \end{align*}
            In the fourth and fifth equation we crucially used that $f$ is strictly increasing.
            Hence, it suffices to show that
            \[
                \P_{st}(\phi) \subset \P_{st\otimes^L \mathcal{L}^n}(\leq \phi) \text{ for every } \phi\in\R.
            \]
            Because this statement is invariant under the shift operator we can assume that $\phi\in(0,1]$, so that
            $E\in\P_{st}(\phi)$
            is a coherent sheaf.
            By Remark \ref{rmk:1}, we need to check that $\phi^+_{st}(E\otimes^L \mathcal{L}^{-n}) \leq \phi_{st}(E)$.
            However, by definition $E\otimes^L \mathcal{L}^{-n}$ is semistable in $st \otimes^L \mathcal{L}^{-n}$.
            By \cite[Theorem 2.7]{Macri2007} the slicings in every stability condition on $C$ are just the relabeled
            slicings of
            $st$ shows that
            $E\otimes^L \mathcal{L}^{-n}$ must also be semistable in $st$.
            Therefore we just need to find the phase of $E\otimes^L \mathcal{L}^{-n}$ with respect to $st$ because
            $\phi^+_{st}(E\otimes^L \mathcal{L}^{-n}) = \phi_{st}(E\otimes^L \mathcal{L}^{-n})$.
            Because $\mathcal{L}^{-n}$ is locally free, we can work with the ordinary tensor product.
            Using the central charge from Definition \ref{defn:st} we obtain
            \begin{align*}
                Z(E) &= -\deg(E) + i\rk(E) \\
                Z(E \otimes \mathcal{L}^{-n}) &= +n\rk(E)\deg(L) - \deg(E) + i\rk(E).
            \end{align*}
            Because $\mathcal{L}$ is ample, i.e $\deg(\mathcal{L}) > 0$, we have that
            $n\rk(E)\deg(\mathcal{L}) \geq 0$ and therefore the
            phase of
            $E \otimes \mathcal{L}^{-n}$ is smaller or equal than the phase of $E$ with respect to $Z$.
            This shows that $E \otimes \mathcal{L}^{-n} \in \P_{st}(\theta)$
            for some $\theta \leq \phi$.
        \end{proof}
    \end{section}
    \begin{section}{The projective line}
        In this section $\T(C)$ denotes the bounded derived category of coherent sheaves over $\mathbb{P}^1$,
        $\sigma \in \Stab(\mathbb{P}^1)$, and as before, $\mathcal{L}$ is an ample line bundle on $\mathbb{P}^1$.
        For an exact autoequivalence, by definition, an object $E$ is semistable in $\sigma$ if and only if $\Phi(E)$ is semistable in $\Phi(\sigma)$.
        The phase does not change.
        By the description of $\Aut(\T(C))$ recalled in Section \ref{sec:prelim}, under an exact autoequivalence, a
        skyscraper sheaf $k(x)$ gets either mapped to itself or shifted.
        By the definition of a slicing $k(x)$ is semistable if and only if shifts of $k(x)$ are semistable.
        All in all this shows that $k(x)$ is semistable in $\sigma$  if and only if $k(x)$ is semistable
        in $\Phi(\sigma)$.
        \begin{lemma}
            \label{lem:semstab_sky}
            Let $\sigma$ be a stability condition on $\T(C)$ and suppose that
            $\sigma \lesssim \sigma \otimes^L \mathcal{L}$ then $k(x)$ is semistable in $\sigma$.
        \end{lemma}
        \begin{proof}
            Take an exact autoequivalence $\Phi$ such that $\Phi(\sigma)$ is of the form described in Theorem \ref{thm:stab}.
            By \cite[Lemma 2.2]{Li2026} we obtain $\Phi(\sigma) \lesssim \Phi(\sigma \otimes^L \mathcal{L})$.
            As explained in Section \ref{sec:prelim}, $\Phi$ is the action of tensoring with a line bundle or the shift functor.
            In both cases there is an isomorphism which makes the action commute when tensoring with $\mathcal{L}$,
            therefore we have
            $\Phi(\sigma) \lesssim \Phi(\sigma) \otimes^L \mathcal{L}$.
            We will show that $k(x)$ is semistable in $\Phi(\sigma)$.

            By Theorem \ref{thm:stab} we already know that $\OO(-1)$ and
            $\OO[-1]$ are semistable
            in $\Phi(\sigma)$
            and we want to show that $\phi(\OO(-1)[1])\geq \phi(\OO)$ with respect to $\Phi(\sigma)$ because then
            all skyscraper sheaves are semistable.

            For $d>0$, we obtain the following chain of equalities:
            \begin{align*}
                \Hom(\OO[-1], \OO(-1)\otimes\OO(-d)) &= \Hom(\OO, \OO(-d-1)[1])\\
                &=\Ext^1(\OO, \OO(-d-1)) \\
                &=\Ext^0(\OO(-d-1), \OO \otimes \omega_{\mathbb{P}^1}) \\
                &=\Hom(\OO(-d-1), \OO(-2)) \\
                &=H^0(\OO(d+1) \otimes \OO(-2)) \\
                &=H^0(\OO(d-1)).
            \end{align*}
            Because $d>0$ this quantity is nonzero.
            Using Lemma \ref{lem:zero_phase} we see that this is only possible if $\phi(\OO[-1])\leq \phi^+(\OO(-1)\otimes\OO(-d))$.
            Using the assumption with $\OO(-1)$ and $\mathcal{L}=\OO(d)$ we obtain $\phi(\OO(-1))> \phi^+(\OO(-1) \otimes \OO(-d))$.
            Combining the two inequalities yields:
            \begin{equation}
                \label{eq:ineq}
                \phi(\OO(-1))> \phi^+(\OO(-1) \otimes \OO(-d)) \geq \phi(\OO[-1]).
            \end{equation}
            Applying the shift functor to both sides yields the result.
        \end{proof}
        \begin{lemma}
            \label{lem:2.2}
            Let $\sigma$ be a stability condition on $\T(C)$ such that all skyscraper sheaves are semistable in $\sigma$.
            Then all skyscraper sheaves have the same phase.
        \end{lemma}
        \begin{proof}
            We will use the same trick as in the previous lemma:
            we apply an appropriate exact autoequivalence $\Phi$ to obtain a stability condition as in Theorem
            \ref{thm:stab}.

            Note that $\Phi(k(x))$ is either $k(x)$ or $k(x)[n]$ for all skyscraper sheaves and some $n\in\Z$.
            We show that all $k(x)$ have the same phase in $\Phi(\sigma)$ and therefore all $k(x)[n]$ have the same
            phase which shows that all $k(x)$ have the same phase in $\sigma$.
            In the category of coherent sheaves over $\mathbb{P}^1$ there exists the following short exact sequence:
            \begin{equation}
                \label{eq:ses_P1}
                0 \lra \OO(-1) \lra \OO \lra k(x) \lra 0.
            \end{equation}
            This short exact sequence gives us a triangle in $\T(C)$ and therefore we must have that $Z([k(x)]) = Z([\OO]) - Z([\OO(-1)])$.
            The right hand side is independent of $k(x)$ and because $k(x)$ is semistable, this is only possible if
            the phases of different skyscraper sheaves are the same modulo $2$.
            We are done if we can show, that the phase of an arbitrary skyscraper sheaf lies in an interval of length $1$.

            By Theorem \ref{thm:stab} the sheaf $\OO$ is semistable and because there is a nonzero morphism
            $\OO \to k(x)$
            we obtain that $\phi(\OO) \leq \phi(k(x))$.
            Furthermore we compute:
            \begin{align*}
                \Hom(k(x), \OO[1]) &= \Ext^1(k(x), \OO) \\
                &=\Ext^0(\OO, k(x) \otimes \omega_{\mathbb{P}^1}) \\
                &=\Hom(\OO, k(x) \otimes \OO(-2)) \\
                &=\Hom(\OO, k(x)) \\
                &\neq 0.
            \end{align*}
            Therefore, altogether we obtain the following chain of inequalities:
            \[
                \phi(\OO) \leq \phi(k(x)) \leq \phi(\OO) + 1.
            \]
        \end{proof}
        \begin{lemma}
            Let $\sigma$ be a stability condition on $\T(C)$.
            If $\sigma \lesssim \sigma \otimes^L \mathcal{L}$ then
            every skyscraper sheaf is stable.
        \end{lemma}
        \begin{proof}
            The category $\mathcal{B}=\langle \OO, \OO(-1)[1] \rangle$ is the heart of a bounded
            t-structure on $\T(C)$.
            By \cite[Proposition 5.3]{Bridgeland2002} stability conditions on $\T(C)$ correspond to stability functions
            on $\mathcal{B}$ with the HN property.
            Notice that we must have $\phi(\OO(-1))<\phi(\OO)$ up to an $\Aut(\T(C))$ action because otherwise the
            condition
            \[
                \phi(\OO(-1)[p]), \phi(\OO)\in (r, r+1]
            \]
            of Theorem \ref{thm:stab} cannot be fulfilled.
            Since $\mathcal{B}$ is generated by $\OO$ and $\OO(-1)[1]$, every stability condition on $\T(C)$,
            up to an $\Aut(\T(C))$ action, is of
            the form presented in \cite[Proposition 3.3]{Okada2004}.

            We will use again the fact that we may show the statement after applying an exact autoequivalence.
            By the two lemmas before we already know that all skyscraper sheaves are semistable of the same phase.
            By Equation \ref{eq:ineq} we furthermore know that $\phi(\OO(-1)[1])> \phi(\OO)$.

            This shows that we are in case two of Okada's proposition.
            The proof of the proposition establishes that the skyscraper sheaves are stable, because they generate the
            category $\P(\phi(k(x)))$ by extensions.

        \end{proof}
        The three preceding lemmas show Theorem \ref{thm:main} $(i)$ for $C=\mathbb{P}^1$.
        For the second part $(ii)$ we explain and modify \cite[Lemma 2.3]{Li2026}.
        In fact, it is enough to show the statement under the assumption that $\mathcal{L} = \OO(1)$.
        Over $\mathbb{P}^1$ every line bundle is uniquely determined by its degree and the degree is additive under the
        operation of the tensor product.
        Because tensoring is an exact autoequivalence we can apply Lemma \ref{lem:powers_of_line_bundles} and the
        result follows.
        \begin{lemma}
            Let $\sigma$ be a stability condition on $\mathbb{P}^1$ such that all skyscraper sheaves are semistable
            of the same phase in $\sigma$, then
            $\sigma \lessapprox \sigma \otimes^L \OO(1)$.
        \end{lemma}
        \begin{proof}
            As in \cite[Lemma 2.3]{Li2026} we will use Lemma 2.2.2 ibid.
            We pick a $\sigma$-stable object $F$, and tensor the triangle corresponding to the short exact sequence
            \eqref{eq:ses_P1} with $F$ to obtain:
            \[
                \OO(-1) \otimes^L_{\OO_{\mathbb{P}^1}} F \lra \OO_{\mathbb{P}^1} \otimes^L_{\OO_{\mathbb{P}^1}} F \lra k(x) \otimes^L_{\OO_{\mathbb{P}^1}} F.
            \]
            We write $i: x \into \mathbb{P}^1$.
            Then we can write $k(x) = Ri_*\OO_x$.
            Using the derived projection formula (see \cite[
                \href{https://stacks.math.columbia.edu/tag/0B55}{Tag 0B55}]{stacks-project}) we obtain
            \[
                Ri_*\OO_x \otimes^L_{\OO_{\mathbb{P}^1}} F = Ri_*(\OO_x \otimes^L_{\OO_x} Li^*F) = Ri_*Li^*F.
            \]
            Using the standard isomorphism, we therefore obtain the triangle
            \[
                F \otimes^L_{\OO_{\mathbb{P}^1}} \OO(-1) \lra  F \lra Ri_*Li^*F.
            \]
            Because $\mathbb{P}^1$ is smooth, $Li^* F$ is a bounded complex of coherent sheaves.
            We can now use Exercise 3.16 in \cite{Huybrechts2006} to write $Li^* F = \bigoplus \mathcal{E}_i[i]$ where
            the $\mathcal{E}_i$ are coherent sheaves on $\text{Spec}(k(x))$.
            This means the $\mathcal{E}_i$ are finite-dimensional dimensional vector spaces over $k(x)$,
            i.e. $\mathcal{E}_i = k(x)^{n_i}$.
            Since $i$ is a closed immersion, $i_*$ is exact and we can apply $i_*$ directly to $Li^* F$.
            Because $Ri_*$ is an additive functor it commutes with direct sums.
            All in all we obtain the following chain of equalities:
            \begin{align*}
                Ri_*Li^*F &= Ri_*(\bigoplus \mathcal{E}_i[i]) \\
                &=Ri_*(\bigoplus k(x)^{n_i}[i]) \\
                &= \bigoplus i_*(\OO_x)^{n_i}[i]
            \end{align*}
            By \cite[Chapter 2, Corollary 1.4.8]{Milicic} we have a triangle
            \[
                \xymatrix@C=.5em{\bigoplus_{\hat{j}} i_*(\OO_x)^{n_i}[i] \ar[rrrr] &&&& \bigoplus i_*(\OO_x)^{n_i}[i]  \ar[dll] \\
                && i_*(\OO_x)^{n_j}[j] \ar@{-->}[ull]}
            \]
            where in the first vertex we leave the index $j$ out.
            By assumption, the skyscraper sheaves $i_*(\OO_x)$ are all semistable of the same phase $\phi$.
            Because $\P_{\sigma}(\phi)$ is abelian the sums of skyscraper sheaves are also semistable of phase $\phi$.
            This means we can combine the triangle above to a HN filtration of $Ri_*Li^*F$, by stepwise removing
            one summand from the second vertex in a way such that $j$ is strictly increasing.
            This shows that the first HN factor $G$ of $Ri_*Li^*F$ is simply a shifted direct sum of skyscraper sheaves,
            i.e. $G = i_*(\OO_x^{n_k}[k])$ for some $k\in\Z$.

            We can now calculate that $\Hom(G, (F \otimes^L_{\OO_{\mathbb{P}^1}} \OO(-1))[1]) = \Hom(G, F[1])$.
            First apply the inverse shift functor to both sides.
            Because $i_*$ commutes with the shift functor we can write $G[-1] = i_* G'$, where
            $G' = \OO_x^{n_k}[k-1]$.
            Using the derived projection formula, \cite[
                \href{https://stacks.math.columbia.edu/tag/08DH}{Tag 08DH}]{stacks-project}
            and the identities found
            in \cite[page 84]{Huybrechts2006} we
            obtain the following chain of equalities:
            \begin{align*}
                \Hom(i_* G' , F \otimes^L_{\OO_{\mathbb{P}^1}} \OO(-1)) &=
                H^0(\mathbb{P}^1,R\mathcal{H}\mathit{om}(R\mathcal{H}\mathit{om}(\OO(-1), i_*G'), F)) \\
                &=H^0(\mathbb{P}^1,R\mathcal{H}\mathit{om}(\OO(-1)^{\vee} \otimes^L_{\OO_{\mathbb{P}^1}} i_*G', F)) \\
                &=H^0(\mathbb{P}^1,R\mathcal{H}\mathit{om}(i_*G' \otimes^L_{\OO_{\mathbb{P}^1}} \OO(1), F)) \\
                &=\Hom(i_*G' \otimes^L_{\OO_{\mathbb{P}^1}} \OO(1), F) \\
                &=\Hom(i_* (G' \otimes^L_{\OO_x} Li^*\OO(1)), F) \\
                &=\Hom(i_* (G' \otimes^L_{\OO_x} \OO_x), F) \\
                &=\Hom(i_*G', F)
            \end{align*}

            We apply $\Hom(G, -)$ to the first triangle to obtain a long exact sequence:
            \[
                \cdots \to \Hom(G, F) \to \Hom(G, Ri_*Li^*F) \to \Hom(G, (F \otimes^L_{\OO_{\mathbb{P}^1}} \OO(-1))[1]) \to \cdots
            \]
            By Lemma \ref{lem:nonzero_HN} $\Hom(G, Ri_*Li^*F) \neq 0$.
            Therefore, using the above calculation we obtain that $\Hom(G, F)$ or $\Hom(G, F[1])$ is nonzero.
            This is only possible if $\phi(G) \leq \phi(F)$ or
            $\phi(G) \leq \phi(F)+ 1$.
            Using Lemma \ref{lemma:P(I)_extension_closed} we therefore obtain
            \begin{align*}
                \phi^+_{\sigma \otimes^L \OO(1)}(F) &= \phi^+_{\sigma}(F \otimes^L \OO(-1)) \\
                &\leq \max\{\phi_{\sigma}(F), \phi_{\sigma}^+(Ri_* Li^* F[-1])\} \\
                &= \max\{\phi_{\sigma}(F), \phi_{\sigma}(G[-1])\} \\
                &= \phi_{\sigma}(F)
            \end{align*}
            By \cite[Lemma 2.2.2]{Li2026} this proves the statement.
        \end{proof}
        Now we just need to prove Proposition \ref{prop:con_P1}:
        \begin{proof}
            By the proof of \cite[Proposition 3.3]{Okada2004}
            for every real number $0<\phi\leq 1$, there exists a
            stability
            condition $\sigma$ on
            $\mathbb{P}^1$ such that
            \[
                \P(\phi) = \langle \OO(-1)[1], \OO_{\mathbb{P}^1} \rangle = \P((0,1]).
            \]
            If $\psi \neq \phi \in (0,1]$, then $\P(\psi) \subset \P((0,1])$.
            However, $\P(\psi)$ can only contain the zero object:
            Suppose for a contradiction that $0\neq E\in\P(\psi)$ and without loss of generality that
            $\psi < \phi$.
            By definition $E$ is also contained in $\P(\phi)$ and the identity morphism is a non zero morphism.
            This cannot be possible by the Hom-vanishing condition of a slicing.

            Therefore, it is enough to check the condition $\sigma \lessapprox \sigma \otimes^L \mathcal{L}$ on shifts of $\P(\phi)$.
            By definition, $\P(\phi + k) = \langle \OO(-1)[1+k], \OO_{\mathbb{P}^1}[k] \rangle$.
            By \cite[Lemma 3.1]{Okada2004} there is a triangle
            \[
                \OO_{\mathbb{P}^1} \lra k(x) \lra \OO(-1)[1].
            \]
            By extension closure this shows that $k(x) \in \P(\phi)$.
            Furthermore this triangle is actually a short exact sequence in $\P(\phi)$ because all vertices are
            contained in $\P(\phi)$.
            This shows that $\sigma$ is not geometric.
            Therefore we only need to confirm that $\sigma \lessapprox \sigma \otimes^L \mathcal{L}$ to obtain a contradiction.

            Using \cite[Lemma 3.1]{Okada2004} again shows there also exists the turned triangle
            \[
                k(x) \lra \OO(-d-1)[1] \lra \OO(-d)[1].
            \]
            Therefore $\OO(-d-1) \in \P(\phi -1)$ for $d\geq 0$.

            Write $\mathcal{L}= \OO(d)$ for $d> 0$.
            We calculate:
            \begin{align*}
                \phi_{\sigma}^+(\OO(-1)[1+k]\otimes^L \OO(-d)) &=\phi_{\sigma}^+(\OO(-1-d)[1+k]) \\
                &= \phi_{\sigma}^+(\OO(-1-d))+1+k \\
                &=\phi -1 + 1 + k \\
                &= \phi + k = \phi_{\sigma}(\OO(-1)[1+k]).
            \end{align*}
            For $\OO_{\mathbb{P}^1}[k]$ we obtain
            \begin{align*}
                \phi_{\sigma}^+(\OO_{\mathbb{P}^1}[k]\otimes^L \OO(-d)) &=\phi_{\sigma}^+(\OO(-d)[k]) \\
                &= \phi_{\sigma}^+(\OO(-d)) + k \\
                &=\phi -1 + k < \phi + k.
            \end{align*}
            If $S\in\P(\phi + k)$ is an extension of $\OO(-1)[1+k]$ and $\OO_{\mathbb{P}^1}[k]
            $, we can apply the derived tensor product
            with $\OO(-d)$ to the triangle to obtain a triangle
            \[
                \OO(-1)[1+k] \otimes^L \OO(-d)\lra S \otimes^L \OO(-d) \lra \OO_{\mathbb{P}^1}[k] \otimes^L \OO(-d).
            \]
            By Lemma \ref{lemma:P(I)_extension_closed} we obtain
            \begin{align*}
                \phi_{\sigma}^+(S \otimes^L \OO(-d)) &\leq \max\{\phi_{\sigma}^+(\OO(-1)[1+k] \otimes^L \OO(-d)),
                \phi_{\sigma}^+(\OO_{\mathbb{P}^1}[k] \otimes^L \OO(-d))\} \\
                &\leq \phi + k
            \end{align*}
            Analogously if the roles of $\OO(-1)[1+k]$ and $\OO_{\mathbb{P}^1}[k]$ are exchanged.
            Inductively this shows that the inequality holds for every object $S\in\P(\phi + k)$
            and therefore we showed that $\sigma \lessapprox \sigma \otimes^L \mathcal{L}$.
        \end{proof}
    \end{section}

    \printbibliography
\end{document}